\let\MYrefstepcounter\refstepcounter
\AddToHook{package/hyperref/before}{\let\refstepcounter\MYrefstepcounter}
\AddToHook{begindocument/before}{\graphicspath{{figures/}}}
\AddToHook{env/definition/begin}{\crefalias{theorem}{definition}}
\AddToHook{env/lemma/begin}{\crefalias{theorem}{lemma}}
\AddToHook{env/corollary/begin}{\crefalias{theorem}{corollary}}
\AddToHook{cmd/appendix/after}{\crefalias{section}{appendix}\crefalias{subsection}{subappendix}}
\documentclass[onefignum,onetabnum]{siamonline250211}

\usepackage{amssymb}
\usepackage{booktabs}
\usepackage{graphicx}
\usepackage{epstopdf}
\ifpdf
  \DeclareGraphicsExtensions{.eps,.pdf,.png,.jpg}
\else
  \DeclareGraphicsExtensions{.eps}
\fi

\usepackage{enumitem}
\setlist[enumerate]{leftmargin=.5in}
\setlist[itemize]{leftmargin=.5in}

\newcommand{\RR}{\mathbb R}
\newcommand{\e}{\mathrm e}
\newcommand{\tr}{\operatorname{tr}}
\newcommand{\T}{\mathsf T}
\newcommand{\norm}[1]{\lVert #1\rVert}
\newcommand{\lab}[1]{\textup{[#1]}}
\allowdisplaybreaks[1]
\headers{Markus--Yamabe counterexamples with certified horseshoes}{D. Sornette, G. Petrillo, and V. Citro}

\title{Explicit planar Markus--Yamabe counterexamples with certified topological horseshoes}

\author{Didier Sornette\thanks{Institute of Risk Analysis, Prediction and Management (Risks-X), Southern University of Science and Technology, Shenzhen 518055, China (\email{dsornette@ethz.ch}).}
\and Giuseppe Petrillo\thanks{CNRS, ENS de Lyon, LPENSL, UMR5672, 69342 Lyon cedex 07, France (\email{giuseppe.petrillo@ens-lyon.fr}).}
\and Vincenzo Citro\thanks{Department of Industrial Engineering, University of Salerno, Fisciano, Italy, and CNR-Nanotec, Rome Unit, P.le Aldo Moro 5, 00185 Rome, Italy. Corresponding author (\email{vcitro@unisa.it}). Member of GNCS--INdAM.}}

\ifpdf
\hypersetup{
  pdftitle={Explicit planar Markus--Yamabe counterexamples with certified topological horseshoes},
  pdfauthor={D. Sornette, G. Petrillo, and V. Citro}
}
\fi

\colorlet{header1}{black}
\colorlet{blue1}{black}
\colorlet{blue2}{black}
\colorlet{maroon}{black}
\colorlet{gold1}{black}
\colorlet{green1}{black}
\colorlet{proofcolor}{black}
\colorlet{red1}{black}
\colorlet{orange1}{black}
\colorlet{siaminlinkcolor}{black}
\colorlet{siamexlinkcolor}{black}
\colorlet{siamreviewcolor}{black}
\hypersetup{hidelinks}
\begin{document}

\maketitle

\begin{abstract}
Addas-Zanata and Gomes showed that global spectral contraction of the Jacobian does not imply global attraction to a fixed point, even for planar diffeomorphisms satisfying their generalized Markus--Yamabe conditions, which add orientation preservation, a repelling point at infinity, and a unique fixed point. We give two explicit real-analytic planar diffeomorphisms illustrating this failure with positive topological entropy: a bounded radial twist composed with an asymmetric kick, and the Gaussian map they proposed as an illustration, for which phase portraits had suggested a horseshoe. The generalized Markus--Yamabe conditions are proved by explicit estimates, and topological horseshoes are certified by computer-assisted covering relations. {\color{black} For the kicked twist, the generalized Markus--Yamabe conditions hold for every positive damping parameter, while the horseshoe certificate covers the damping interval \([0,0.01]\), including the area-preserving endpoint.}
We prove a quantitative robustness theorem for general planar maps, without requiring perturbations to preserve the Gaussian map's H\'enon-type companion form, a constant determinant, or the kick--twist factorization. Separate inequalities in the theorem control the generalized Markus--Yamabe conditions and persistence of the certified graph of covering relations. Evaluating them yields explicit uniformly $C^1$-open neighborhoods of both examples and a real-analytic counterexample with variable determinant near the kicked twist. Positive entropy also forces exponential growth of determinant-normalized Jacobian products along some orbits, although each normalized factor has spectral radius one. The horseshoes are not shown to attract.
\end{abstract}



\section{Introduction}\label{sec:intro}
The Markus--Yamabe problem \cite{MarkusYamabe1960} asks whether the origin is a global attractor of a differential equation $\dot x=f(x)$ in $\RR^n$ with $f(0)=0$ whose Jacobian has eigenvalues with negative real part at every point. Replacing the flow by the iterates of a map leads to the discrete Markus--Yamabe problem \cite{CimaGasullManosas1999}. It asks whether a $C^1$ map $F:\RR^2\to\RR^2$ that fixes the origin and whose Jacobian matrix $DF(z)$ has spectral radius $\rho$ less than one at every point $z$,
\begin{equation}
 \rho(DF(z))<1,\qquad z\in\RR^2,
 \label{eq:MY}
\end{equation}
necessarily attracts every forward orbit to the origin. For differential equations the answer is affirmative in the plane, as shown independently by Gutierrez \cite{Gutierrez1995}, Glutsyuk \cite{Glutsyuk1994}, and Fessler \cite{Fessler1995}, and negative in dimension three and higher, where Cima et al.\ \cite{Cima1997} gave polynomial counterexamples with orbits escaping to infinity. For maps the answer is affirmative in the planar polynomial class but negative for general planar maps \cite{CimaGasullManosas1999}. Addas-Zanata and Gomes \cite{AddasGomes2011} consider a stronger setting.
\begin{definition}[Generalized Markus--Yamabe conditions \cite{AddasGomes2011}]\label{def:gmy}
A $C^1$ diffeomorphism $F$ of $\RR^2$ satisfies the generalized Markus--Yamabe conditions if
\begin{enumerate}[label=\textup{(G\arabic*)},leftmargin=3em]
\item $0<\det DF(z)<1$ for every $z\in\RR^2$,
\item $\rho(DF(z))<1$ for every $z\in\RR^2$,
\item the point at infinity is a repeller in the sense of Addas-Zanata and Gomes \cite{AddasGomes2011}, that is, there are simple closed curves $\Gamma$ surrounding the origin and arbitrarily far from it such that $F(\Gamma)$ lies in the open disk bounded by $\Gamma$,
\item $F$ has a unique fixed point.
\end{enumerate}
\end{definition}
Condition (G2) is \cref{eq:MY}, and (G1) follows from it when $F$ preserves orientation. Condition (G3) is often called dissipativity, and (G4) follows from the other three by a fixed-point index argument: by (G2) every fixed point has index $+1$, and by (G3) the indices of the fixed points inside $\Gamma$ add up to $1$, as noted in \cite{AddasGomes2011}. In each of our examples we exhibit arbitrarily large disks $D$ (ellipses, for the Gaussian map in its original coordinates) with $F(\overline D)\subset D$ that every forward orbit eventually enters. We call such disks absorbing, and their boundaries give (G3). Addas-Zanata and Gomes gave an existence argument for a diffeomorphism that satisfies these conditions and has a horseshoe, and proposed a Gaussian map as an illustration. Cima, Gasull, and Ma\~nosas subsequently noted the difficulty of proving the transverse intersections of stable and unstable manifolds suggested by its phase portraits \cite{CimaGasullManosas2011}.

The derivative of an iterate is an ordered product of Jacobians, and its growth cannot in general be deduced from the eigenvalues of the individual factors. In two related papers \cite{CitroPetrilloSornette2026,CPSprx} we develop a geometric and spectral theory of this growth, which we call the non-normal dynamical ratchet. Here we prove global inequalities for two explicit maps, certify positive entropy for both, and show that both properties persist under perturbations of arbitrary algebraic form.

\Cref{sec:results} states the results for both maps. \Cref{sec:twist,sec:gauss} construct the two maps and their covering chains, \cref{sec:robust} proves the robustness theorem, and \cref{sec:verification} describes how the certificates are verified. The main new theoretical result, \cref{thm:robust}, gives two separate tolerances. A bound on the derivative of the perturbation over the whole plane preserves the generalized conditions, and a bound on the displacement it causes along finitely many orbit segments preserves the covering relations. \Cref{app:proofs} contains the analytical proofs and \cref{app:cv} the verification method. Throughout, \lab{T} denotes an analytical result, \lab{CV} a computer-validated result, and \lab{N} a numerical observation.

\section{Main results and their dynamical implications}\label{sec:results}
This section presents two explicit maps of the plane, a kicked twist in \cref{sec:kickedtwist} and the Gaussian map of Addas-Zanata and Gomes in \cref{sec:gaussmap}. For both, the Jacobian has spectral radius less than one at every point, for the kicked twist as soon as the damping is positive, and yet an iterate of each map has a topological horseshoe. In the statements below, a topological horseshoe means a compact set invariant under an iterate, on which that iterate is semiconjugate to the full two-sided shift on two symbols.

We prove such horseshoes with covering relations in the sense of Zgliczy\'nski and Gidea \cite{ZgliczynskiGidea2004}. An h-set $N$ is a parallelogram with an unstable coordinate $\xi$ and a stable coordinate $\zeta$, both ranging over $[-1,1]$, and its exit edges are $\xi=\pm1$. A covering relation $N\overset{F^m}{\Longrightarrow}M$ means, roughly, that $F^m$ stretches $N$ across $M$ in the unstable direction, mapping the exit edges of $N$ outside $M$, while the image stays inside $M$ in the stable direction. We call it strict when the inequalities \cref{eq:cover} of \cref{app:cv} hold with positive margins. A loop is a chain of covering relations that starts and ends at the same h-set, and a covering certificate is a finite list of h-sets and strict covering relations verified in interval arithmetic. When $\det DF=k^2$ is constant, we call $k^{-1}DF$ the normalized derivative. It has determinant one. For an ergodic invariant measure $\nu$ we write $\lambda_1(\nu)\ge\lambda_2(\nu)$ for its Lyapunov exponents. Since the plane is not compact, every topological entropy bound below refers to the restriction of the map to a compact invariant set.

\subsection{A bounded kicked twist}\label{sec:kickedtwist}
The first example is built from three elementary maps of the plane. The first is a radial twist $T_*$, which rotates each point $z$ about the origin by an angle $\Phi_*(|z|)$ that depends only on its distance from the origin. It preserves area and maps every circle centered at the origin to itself. The second is a shear $S_g$, which moves each point vertically by an amount $g(x)$ that depends only on its horizontal coordinate. It also preserves area, and we call it a kick, as in kicked oscillators, where an impulsive force acts once per period. The third is a uniform contraction by a factor $k=(1+\tau)^{-1}$, where $\tau\ge0$ is a damping parameter. The kicked twist $f_\tau$ applies the kick, then the twist, then the contraction:
\begin{align}
 T_*(z)&=z\e^{i\Phi_*(|z|)}, &
 \Phi_*(r)&=1+\frac{0.2r^2}{1+r^2},\label{eq:twist}\\
 S_g(x,y)&=(x,y+g(x)), &
 g(x)&=1.3\left[\cos x-1-\tfrac13\sin2x-\tfrac19(\cos3x-1)\right],\label{eq:kick}\\
 f_\tau&=kT_*\circ S_g, & k&=(1+\tau)^{-1}.\label{eq:kicked}
\end{align}
A twist alone preserves every circle and therefore cannot produce homoclinic points or horseshoes. Twist maps perturbed near an elliptic fixed point are a classical source of both \cite{Zehnder1973}. Here the kick is such a perturbation, but its size is fixed and not small, so we do not rely on a perturbation theorem and prove the horseshoe directly with covering relations. Two choices make this work. First, the rotation angle $\Phi_*$ increases from $1$ at the origin towards $1.2$ at infinity and never leaves this range. In the twist displayed in the author version of \cite{AddasGomes2011}, the angle grows without bound with the radius, and so does the derivative, as shown in \cref{sec:gap}. Here the derivative stays bounded on the whole plane. Second, the slope $g'$ of the kick ranges from $-13/15$ to $2.6$. As shown in \cref{sec:trace}, the Jacobian eigenvalues stay nonreal for a wider range of positive kick slopes than of negative ones, and $g$ is chosen to use the wider positive range. Since $g(0)=0$, the origin is fixed, and since $T_*$ and $S_g$ preserve area, $\det Df_\tau=k^2$, so that the map preserves area for $\tau=0$ and contracts it for $\tau>0$.

\begin{theorem}[Explicit kicked twist]\label{thm:twist}
For every $\tau\ge0$, the map~\eqref{eq:kicked} is a real-analytic diffeomorphism of $\RR^2$, with a unique fixed point at the origin, and
\begin{equation}
 \det Df_\tau=k^2,\qquad \rho(Df_\tau)=k,\qquad
 |\tr Df_\tau|<1.96k
 \quad\text{everywhere}.\label{eq:twistspectrum}
\end{equation}
The eigenvalues are nonreal, and for $\tau>0$ the origin is locally attracting and the disk centered at the origin with radius $3.4/\tau$ is forward invariant and absorbing \lab{T}.

For every $\tau\in[0,0.01]$ the map $f_\tau^{40}$ has a topological horseshoe \lab{CV}. The proof uses the covering certificate of \cref{sec:twistcert}, made of two loops of lengths $5$ and $40$ through an h-set $N$. Counting all concatenations of these loops gives
\begin{equation}
 h_{\rm top}(f_\tau)\ge h_{5,40}>0.04173,\qquad
 \lambda_1(\nu_\tau)\ge0.04173\label{eq:twistentropy}
\end{equation}
for some ergodic invariant probability measure $\nu_\tau$ on the associated compact invariant set. Here $h_{\ell_1,\ell_2}$ denotes the positive root of $\e^{-\ell_1h}+\e^{-\ell_2h}=1$, see \cref{cor:renewal} in \cref{sec:entropy}. The computer-assisted part uses the data and checks described in \cref{sec:twistcert,sec:verification}.
\end{theorem}

The analytical proof is given in \cref{proof:twist}. At $\tau=0$ the map preserves area and its Jacobian eigenvalues have modulus one, so at this endpoint the map does not satisfy the strict condition~\eqref{eq:MY} and is not a counterexample. For every positive damping in the certified interval the map satisfies the generalized conditions, and the compact invariant set of \cref{cor:renewal} contains orbits that do not converge to the fixed point. Even at $\tau=0.01$ the map contracts area only by the factor $1/1.01^2\simeq0.9803$, so the whole certified interval is close to the area-preserving case.

\subsection{\texorpdfstring{The Gaussian map of Addas-Zanata and Gomes}{The Gaussian map of Addas-Zanata and Gomes}}\label{sec:gaussmap}
The second example is the Gaussian map that Addas-Zanata and Gomes proposed as an illustration, for which phase portraits had suggested a horseshoe. We prove that this map has a topological horseshoe. We do not prove the transverse homoclinic intersections suggested by the phase portraits. In their coordinates the map is
\begin{equation}
 (x,x')\longmapsto(a\e^{-x^2}-b_1 x',\ b_2 x).
 \label{eq:gaussMY}
\end{equation}
Putting $b=b_1b_2$, and using $(u,v)=(x'/b_2,x)$, gives the conjugate recurrence map
\begin{equation}
 F_G(u,v)=(v,a\e^{-v^2}-bu).
 \label{eq:gaussrec}
\end{equation}

\begin{theorem}[Gaussian example]\label{thm:gauss}
At the parameters of Figure~2 in Addas-Zanata and Gomes \cite{AddasGomes2011}, $a=2$ and $b_1=b_2=0.997$, that is, $b=0.994009$, the map~\eqref{eq:gaussrec} is a real-analytic diffeomorphism satisfying the generalized Markus--Yamabe conditions, after translation of its fixed point to the origin, and its Jacobian eigenvalues are nonreal with modulus $0.997$ at every point \lab{T}. The interval computations certify an attracting period-three orbit, a period-three saddle, and a period-seven saddle, in addition to the fixed point \lab{CV}. The covering certificate of \cref{sec:gausscert}, which consists of two loops through an h-set $N$ of lengths $6$ and $40$, gives a topological horseshoe for $F_G^{46}$ \lab{CV}, and counting all concatenations of the two loops gives
\begin{equation}
 h_{\rm top}(F_G)\ge h_{6,40}>0.03911,\qquad
 \lambda_1(\nu_G)\ge0.03911\label{eq:gaussentropy}
\end{equation}
for some ergodic invariant probability measure $\nu_G$ on the associated compact invariant set.
\end{theorem}

\Cref{sec:gauss} describes the periodic orbits and the covering construction. The horseshoe coexists with two attractors, the fixed point and the attracting period-three orbit, and numerically computed forward orbits often converge to one of them.

\subsection{Entropy and exponential tangent growth}\label{sec:entropy}
The following lemma, also used in \cite{CPSprx}, shows that a topological horseshoe for $F^n$ on $|\mathcal A|$ symbols carries an ergodic measure whose largest Lyapunov exponent is at least $\ln|\mathcal A|/n$.
\begin{lemma}[Entropy bound for a planar diffeomorphism]\label{lem:entropy}
Let $F$ be a $C^1$ diffeomorphism of $\RR^2$, and let $\mathcal K$ be compact and invariant under $F^n$, $n\ge1$. Suppose there is a continuous surjection $\pi:\mathcal K\to\mathcal A^{\mathbb Z}$ with $\pi\circ F^n=\sigma\circ\pi$, where $\sigma$ is the full two-sided shift on a finite alphabet $\mathcal A$ with $|\mathcal A|\ge2$. Then there is an ergodic $F$-invariant probability measure $\nu$ on $\mathcal K_F=\bigcup_{j=0}^{n-1}F^j(\mathcal K)$ satisfying
\begin{equation}
 h_{\rm top}(F|_{\mathcal K_F})\ge h_\nu(F)\ge\frac{\ln|\mathcal A|}{n},\qquad
 \lambda_1(\nu)\ge h_\nu(F).\label{eq:entropy}
\end{equation}
If $0<|\det DF|\le b_+<1$ on $\mathcal K_F$, then
\begin{equation}
 \lambda_2(\nu)\le\ln b_+-\frac{\ln|\mathcal A|}{n}<0.\label{eq:entropy2}
\end{equation}
\end{lemma}
The proof is given in \cref{proof:entropy}. Two loops of different lengths through the same h-set give a sharper bound when all their concatenations are counted.
\begin{corollary}[Renewal bound]\label{cor:renewal}
Let $F$ be a $C^1$ diffeomorphism of $\RR^2$, and let $N$ and $H$ be disjoint h-sets. Suppose that there are strict covering relations $N\overset{F^{\ell_1}}{\Longrightarrow}N$ and $N\overset{F^{\ell_1}}{\Longrightarrow}H$, and a strict covering chain from $H$ back to $N$, so that the second loop has total iterate length $\ell_2>\ell_1$. Let $h_{\ell_1,\ell_2}>0$ solve $\e^{-\ell_1h}+\e^{-\ell_2h}=1$. Then $F$ has a compact invariant set $\mathcal K_\infty$ with $h_{\rm top}(F|_{\mathcal K_\infty})\ge h_{\ell_1,\ell_2}$. For every $h<h_{\ell_1,\ell_2}$ there is an ergodic $F$-invariant probability measure $\nu$ on $\mathcal K_\infty$ with $\lambda_1(\nu)\ge h_\nu(F)\ge h$, and $\lambda_2(\nu)\le\ln b_+-h$ if $0<|\det DF|\le b_+<1$ on $\mathcal K_\infty$.
\end{corollary}
The proof is given in \cref{proof:renewal}. Call $\mathsf a$ the loop $N\Rightarrow N$ and $\mathsf b$ the loop through $H$, and let $C_m$ be the number of words in $\mathsf a$ and $\mathsf b$ of total iterate length $m$. For the kicked twist the words $\mathsf a^8$ and $\mathsf b$ both have length $40$, and for the Gaussian map the words $\mathsf{ab}$ and $\mathsf{ba}$ both have length $46$. Applied to the two-shift on these two words, \cref{lem:entropy} counts only $2^j$ of the $C_{j\ell}$ words of length $j\ell$, where $\ell=40$ or $46$, and gives $\ln2/40\simeq0.01733$ and $\ln2/46\simeq0.01507$. Counting all words gives $h_{5,40}\simeq0.041737$ and $h_{6,40}\simeq0.039114$.

\section{Construction and certification of the kicked twist}\label{sec:twist}
The proof of \cref{thm:twist} has two parts. A trace bound valid on the whole plane shows that $k^{-1}Df_\tau$ has nonreal eigenvalues of modulus one at every point, and a finite chain of covering relations, verified on a compact set, gives the horseshoe for $f_\tau^{40}$.

\subsection{From an unbounded twist to an explicit bounded construction}\label{sec:gap}
Addas-Zanata and Gomes \cite{AddasGomes2011} give an existence argument for a planar map that satisfies the generalized Markus--Yamabe conditions and has a horseshoe. In the author version of \cite{AddasGomes2011}, the argument starts from the area-preserving twist
\begin{equation}
 T_0(z)=z\e^{i(\theta_0+|z|^2)},\label{eq:twist0}
\end{equation}
whose rotation angle grows without bound with the radius, and modifies it by a perturbation supported in a bounded disk. We now show that the derivative of $T_0$ grows without bound with the radius.
For a radial rotation $T(z)=z\e^{i\Phi(r)}$, $r=|z|$, direct differentiation yields
\begin{equation}
 \det DT=1,\qquad \tr DT=2\cos\Phi(r)-r\Phi'(r)\sin\Phi(r).\label{eq:twisttrace}
\end{equation}
The trace of the specific twist~\eqref{eq:twist0} equals $-2r^2$ on circles where $\theta_0+r^2=\pi/2\pmod{2\pi}$. There, for $r>1$, its eigenvalues are
\begin{equation}
 -r^2\pm\sqrt{r^4-1}.\label{eq:unboundedeigs}
\end{equation}
Their moduli are reciprocal, and the larger diverges as $r\to\infty$. Thus, a perturbation supported in a bounded disk, followed by any fixed positive scaling, cannot yield \cref{eq:MY} for this particular twist. This observation concerns only the construction displayed in the author version of \cite{AddasGomes2011}, which perturbs this twist inside a disk and then contracts it uniformly. We do not question their existence theorem, and other constructions may avoid this difficulty. The 2010 thesis of Gomes \cite{Gomes2010} also reports a counterexample with a transverse homoclinic intersection. Our construction was developed independently of this thesis, and we make no claim of priority over it. Every step of our construction can be verified from the stated formulas and the archived data.

The bounded twist~\eqref{eq:twist} instead has $1\le\Phi_*<1.2$ and
\begin{equation}
 0\le\kappa:=r\Phi_*'(r)=\frac{0.4r^2}{(1+r^2)^2}\le0.1.\label{eq:kappa}
\end{equation}
Its Jacobian therefore has determinant one and, by \cref{eq:twisttrace}, a trace bounded away from $\pm2$ uniformly on the plane.

\subsection{Global trace control and the asymmetric kick}\label{sec:trace}
We choose the kick so that the trace of $Df_0$ stays strictly between $-2$ and $2$ at every point. Writing $w=S_g(z)=r\e^{i\psi}$, $\Phi=\Phi_*(r)$, the trace of the undamped map is
\begin{align}
 \tr Df_0&=\alpha-\beta g'(x),\label{eq:tracekick}\\
 \alpha&=2\cos\Phi-\kappa\sin\Phi,\qquad
 \beta=\sin\Phi+\kappa\sin(\Phi+\psi)\sin\psi.\label{eq:alphabeta}
\end{align}
\Cref{proof:twist} gives $0.7245<\alpha<1.0807$ and $0<\beta<1.0091$. Since $\beta>0$, the trace stays strictly between $-2$ and $2$ whenever $g'$ lies strictly between $(\alpha-2)/\beta$ and $(\alpha+2)/\beta$, an interval that extends further on the positive side. The kick \cref{eq:kick} uses this:
\begin{equation}
 g'(x)=\frac{1.3}{3}\big[4\sin^2x(1-\sin x)-2\big],\qquad
 -\frac{13}{15}\le g'(x)\le2.6.\label{eq:gprime}
\end{equation}
The resulting trace lies strictly between $-1.90$ and $1.96$. The kick can be written as a shifted version of the odd profile $g_{\rm o}(x)=1.3(\sin x+\tfrac13\sin2x+\tfrac19\sin3x)$, namely $g(x)=g_{\rm o}(x+\pi/2)-g_{\rm o}(\pi/2)$. The two profiles therefore have the same range of slopes and satisfy the same trace bound. They differ in where the steep slope lies relative to the fixed point, since $g_{\rm o}'(0)=2.6$ while $g'(0)=-13/15$. In exploratory runs at $\tau=0.01$, the odd profile showed only thin chaotic layers and no chaotic transient lasting $10^3$ steps, whereas the shifted kick produces the excursion used in the certificate \lab{N}. We chose the shifted kick for this reason, although the odd profile may also have a horseshoe.

\subsection{Covering loops and symbolic dynamics}\label{sec:twistcert}
The horseshoe of the kicked twist is built around a saddle periodic orbit and a numerically computed orbit segment that leaves it and returns to it. At $\tau=0.01$ the map has a saddle orbit of period five through $p_0\simeq(-3.0354,2.7019)$, and the eigenvalues of $Df_\tau^5$ at $p_0$ are $16.0026$ and $0.05657$. We call excursion a numerically computed orbit segment that leaves a neighborhood of the saddle orbit along its unstable manifold and returns along its stable manifold, suggesting a homoclinic connection. Here the excursion stays outside the $0.1$-neighborhood of the periodic orbit for $17$ iterates, and along it the sine of the angle between the numerically computed tangent directions of the unstable and stable manifolds is at least $0.56$ [\cref{fig:tangle}(a)] \lab{N}. The numerical orbit and these directions are used only to place and orient the h-sets, and the covering relations are then verified for these h-sets as given.

The covering construction uses an h-set $N$ centered at $p_0$ and $31$ h-sets $H_0,\ldots,H_{30}$ along the excursion. The half-widths of an h-set are the lengths of the two columns of its frame matrix in \cref{eq:charts}, along the unstable and the stable direction. Both half-widths of $N$ are $10^{-3}$, and the $H_i$ have unstable half-widths at most $3\times10^{-3}$ and stable half-widths at least $10^{-4}$. In the notation defined in \cref{app:cv}, its $33$ strict covering relations are
\begin{align}
 &N\overset{f_\tau^5}{\Longrightarrow}N,\nonumber\\
 &N\overset{f_\tau^5}{\Longrightarrow}H_0
 \overset{f_\tau}{\Longrightarrow}\cdots
 \overset{f_\tau}{\Longrightarrow}H_{30}
 \overset{f_\tau^5}{\Longrightarrow}N,\qquad N\cap H_0=\varnothing.
 \label{eq:chain}
\end{align}
We call branch the pair of relations $N\Rightarrow N$ and $N\Rightarrow H_0$, which start from $N$ with the same iterate $f_\tau^5$. The image $f_\tau^5(N)$, a thin strip of approximate half-length $1.6\times10^{-2}$ and half-thickness $6\times10^{-5}$, crosses both $N$ and $H_0$, and $H_0$ is centered about $6.3\times10^{-3}$ from $p_0$ along the unstable direction [\cref{fig:tangle}(c)]. The excursion loop consists of the relation $N\Rightarrow H_0$, thirty single-step relations and the return $H_{30}\Rightarrow N$, for a total of $5+30+5=40$ iterates. Eight repetitions of the short loop also take $40$ iterates, and since $N$ and $H_0$ are disjoint, the two words are distinguished after five iterates. Free concatenation of these two words gives the two-shift for $f_\tau^{40}$, and \cref{cor:renewal} with $\ell_1=5$ and $\ell_2=40$ counts all concatenations of the two loops and gives \eqref{eq:twistentropy}.

For the parameter-uniform computation, the interval $[0,0.01]$ is divided into $200$ closed intervals of length $5\times10^{-5}$, and the centers are continued affinely within each interval. Each interval has its own fixed chart matrices. \Cref{sec:verification} reports the verified covering margins, including those at the endpoints and across the entire interval.

\section{The Gaussian example: local stability and symbolic dynamics}\label{sec:gauss}
Unlike the kicked twist, the Gaussian map comes from the second-order scalar recurrence $x_{n+1}=a\e^{-x_n^2}-bx_{n-1}$, written in companion form as the map \eqref{eq:gaussrec} with $(u,v)=(x_{n-1},x_n)$. At the parameters of \cref{thm:gauss}, every Jacobian of $F_G$ has spectral radius $\sqrt b$, so its attracting and its saddle periodic orbits are subject to the same one-step spectral radius.

\subsection{\texorpdfstring{Spectral bounds and periodic orbits}{Spectral bounds and periodic orbits}}
{\color{black}Cima, Gasull, and Ma\~nosas \cite{CimaGasullManosas1999} previously identified two period-three orbits of the Gaussian map and discussed their persistence under weak dissipation. Our interval computations certify their existence and stability classifications at the specific parameters of Addas-Zanata and Gomes \cite{AddasGomes2011}, together with a period-seven saddle.}

The Jacobian of \cref{eq:gaussrec} and the bound on its trace are
\begin{equation}
 DF_G=\begin{pmatrix}0&1\\-b&t\end{pmatrix},\qquad
 t=-2av\e^{-v^2},\qquad |t|\le\mu_G=a\sqrt{2/\e}.
 \label{eq:gaussjac}
\end{equation}
For $a>0$, $0<b<1$, and $a^2/(2\e)<b$, this gives nonreal eigenvalues of modulus $\sqrt b$ everywhere. The existence of absorbing ellipses, which gives (G3), and the uniqueness of the fixed point follow from the estimates in \cref{proof:gauss}. For $a=2$ and $b=0.994009$, we have $\mu_G\simeq1.71553$. The Jacobians \cref{eq:gaussjac} with $|t|\le\mu_G$ form a family of matrices whose joint spectral radius, the largest exponential growth rate per step of their products, equals $kq(\mu_G/k)\simeq2.17297$, with $k=\sqrt b$ and $q$ the shear norm of \cref{eq:shearnorm}. The normalized derivative in the rescaled coordinates of \cref{eq:gaussbalanced} gives this value as an upper bound, and the period-two product of the matrices with $t=\pm\mu_G$ attains it.

Each periodic orbit is proved to exist by the interval Krawczyk method \cite{Krawczyk1969,Moore1977}. Around its numerical approximation we take a box of radius $10^{-8}$ and check in interval arithmetic that the Krawczyk image of the box lies strictly inside it, which guarantees a unique zero of $F_G^P-\operatorname{Id}$ in the box. Excluding the proper divisors of $P$, as described in \cref{sec:verification}, then shows that $P$ is the minimal period. For the four Gaussian orbits, namely the fixed point, the two period-three orbits and the period-seven orbit, the radius of this image is less than $1.36\times10^{-4}$ times the radius of the box. The fixed point is $x^*\simeq0.6539760044$, and the attracting period-three orbit and the period-three saddle have, respectively, the rounded coordinate sequences
\begin{equation}
 \begin{split}
 &(0.01306128593,\ 0.02587684217,\ 1.98567819060),\\
 &(-0.18514241259,\ 0.96255485986,\ 0.97589796986).
 \end{split}\label{eq:gausscycles}
\end{equation}
\Cref{tab:periodic} lists the multipliers and growth rates of these orbits and of a period-seven saddle that starts near $(1.086399,1.316353)$. Along both period-three orbits every Jacobian has spectral radius $\sqrt b$, yet one orbit is a sink and the other a saddle.

\begin{table}[htbp]
 \centering
 \footnotesize
 \caption{Periodic orbits of the Gaussian map with $a=2$ and $b=0.994009$. Interval arithmetic certifies the existence, minimal period and stability type of each orbit. The multipliers $\Lambda$ and the growth rate $P^{-1}\ln|\Lambda_{\max}|$ per iteration, with $P$ the period, are floating-point estimates shown rounded.}\label{tab:periodic}
 \begin{tabular}{lcc}
 \toprule
 Orbit & Multipliers & $P^{-1}\ln|\Lambda_{\max}|$\\
 \midrule
 Period 3, sink & $0.153504\pm0.979066i$ & $-0.003005$\\
 Period 3, saddle & $3.676934,\ 0.267107$ & $0.4340$\\
 Period 7, saddle & $2.743657,\ 0.349464$ & $0.1442$\\
 \bottomrule
 \end{tabular}
\end{table}

\subsection{A covering chain passing near a tangency}\label{sec:gausscert}
\begin{figure}[tbp]
 \centering
 \includegraphics[width=\textwidth]{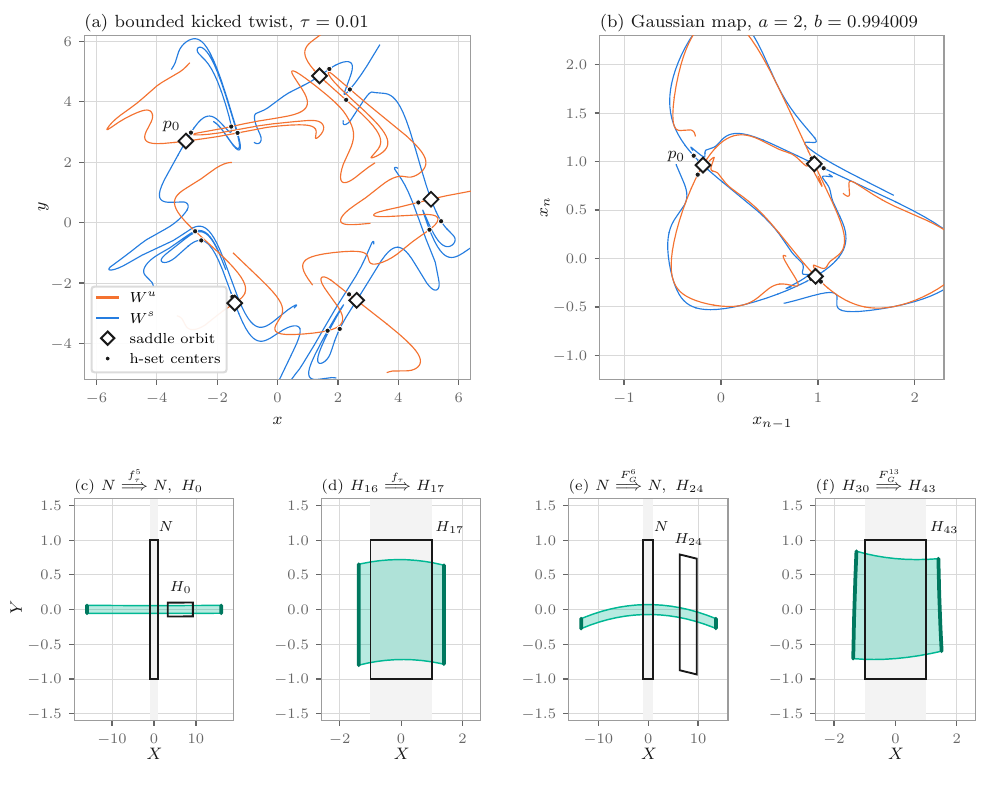}
 \caption{Topological horseshoe constructions in the two Markus--Yamabe examples. (a) Numerical unstable (orange) and stable (blue) manifolds of the period-five saddle of the kicked twist at $\tau=0.01$, with diamonds marking the saddle orbit and dots the centers of the h-sets used in the certificate. (b) The same for the period-three saddle of the Gaussian map at $a=2$, $b=0.994009$. (c,d) The branch and the single-step covering with the smallest stable margin in \cref{eq:chain}. (e,f) The branch and the thirteen-step covering in \cref{eq:gausschain}. Panels (c)--(f) use the coordinates $(X,Y)$ of the target chart~\eqref{eq:charts}, in which the target h-set is the square $|X|,|Y|\le1$ (shaded band: $|X|\le1$). In (c) and (e) this is the chart of $N$, and the second outlined parallelogram is $H_0$ or $H_{24}$ in the same chart. The green regions are numerical images of the source h-sets, and the thick dark-green curves are the images of their exit edges $\xi=\pm1$, which must lie outside the band. These are floating-point visualizations, not interval enclosures.}\label{fig:tangle}
\end{figure}

For the Gaussian map the horseshoe is built around the period-three saddle and an excursion, in the sense of \cref{sec:twistcert}, which stays outside the $0.05$-neighborhood of the saddle orbit for $18$ steps. Along it the sine of the angle between the numerically computed tangent directions of the stable and unstable manifolds drops to $0.013$ \lab{N}. Near this almost tangent stretch, single-step enclosures are hard to verify, so the chain crosses it with one longer covering step [\cref{fig:tangle}(b,f)].

The set $N$ is centered at $p_0\simeq(-0.18514,0.96255)$, with unstable and stable half-widths $10^{-3}$ and $3\times10^{-4}$. Together with $20$ h-sets along the excursion it gives the following $22$ strict relations, where the index of $H_i$ is the iterate number along the numerically computed orbit, which lies in $N$ at the indices $18$ and $58$. Thus $H_i\Rightarrow H_j$ uses $F_G^{\,j-i}$, and the thirteen-step relation skips $H_{31},\ldots,H_{42}$:
\begin{align}
 &N\overset{F_G^6}{\Longrightarrow}N,\nonumber\\
 &N\overset{F_G^6}{\Longrightarrow}H_{24}
 \overset{F_G}{\Longrightarrow}\cdots\overset{F_G}{\Longrightarrow}H_{30}
 \overset{F_G^{13}}{\Longrightarrow}H_{43}\nonumber\\
 &\hspace{22mm}\overset{F_G}{\Longrightarrow}\cdots\overset{F_G}{\Longrightarrow}H_{55}
 \overset{F_G^3}{\Longrightarrow}N,\qquad N\cap H_{24}=\varnothing.
 \label{eq:gausschain}
\end{align}
In \cref{eq:gausschain} two relations leave $N$, one returning to $N$ and one going to $H_{24}$. Both use $F_G^6$, that is, two periods of the saddle orbit, so that the image $F_G^6(N)$ crosses both $N$ and $H_{24}$ as a thin strip of approximate half-length $1.35\times10^{-2}$ and half-thickness $2\times10^{-5}$ [\cref{fig:tangle}(e)]. The chain \eqref{eq:gausschain} thus contains two loops through $N$, a short loop of six steps around the saddle orbit and the excursion loop, which takes $6+6+13+12+3=40$ steps. Following the two loops in either order gives two words of the same length $46$, which separate after six steps, and their free concatenation yields a two-shift for $F_G^{46}$. Counting all concatenations of the two loops instead, \cref{cor:renewal} with $\ell_1=6$ and $\ell_2=40$ gives the entropy bound \eqref{eq:gaussentropy}. The minimum verified margins over these $22$ relations are given in \cref{tab:certificates}.

\section{\texorpdfstring{Robustness under general planar perturbations}{Robustness under general planar perturbations}}\label{sec:robust}
{\color{black} The qualitative robustness of horseshoes under perturbations is established in the literature. Our contribution is to provide explicit quantitative conditions that simultaneously preserve global spectral contraction, dissipativity, uniqueness of the fixed point, and the certified symbolic dynamics under general planar perturbations.}

Because the bounds in \cref{thm:twist,thm:gauss} are strict, one expects both properties to survive small changes of the formulas, and we prove this with explicit tolerances. In \cite{CPSprx}, the persistence of these properties is proved for maps in companion form $(u,v)\mapsto(v,\varphi(u,v))$, which is how a second-order scalar recurrence $x_{n+1}=\varphi(x_{n-1},x_n)$ is written as a planar map. The Gaussian map \eqref{eq:gaussrec} has this form. Here the perturbation may change both components of the map. The generalized conditions need a bound on the derivative of the perturbation over the whole plane, and the covering relations need a bound on the displacement it causes along finitely many orbit segments. \Cref{thm:robust} gives both.

\subsection{An explicit open-family theorem}
We work in Euclidean coordinates, with $\norm{\cdot}_2$ denoting the vector norm or the induced operator norm. For the base maps considered here, which have constant determinant, the normalized derivative lies in a bounded set of matrices of $\mathrm{SL}(2,\RR)$ whose traces stay uniformly away from $\pm2$. We measure a perturbation $p=G-F$ by $\norm{p(0)}_2+\sup_z\norm{Dp(z)}_2$, which we call the anchored norm. It controls the derivative everywhere and the displacement at one point, and allows $p$ to grow linearly at infinity.

\begin{theorem}[Robust planar Markus--Yamabe families \lab{T}]\label{thm:robust}
Let $F$ be a $C^1$ diffeomorphism of $\RR^2$. Assume there exist $0<k<1$, $L\ge1$, $0<\Theta<2$, and $A\ge0$ such that, everywhere,
\begin{equation}
 \det DF=k^2,\qquad \norm{DF}_2\le kL,\qquad
 |\tr DF|\le k\Theta,\qquad \norm{F(z)}_2\le k\norm{z}_2+A.
 \label{eq:basebounds}
\end{equation}
For $G=F+p$ with $p\in C^1(\RR^2,\RR^2)$, put $d_0=\norm{p(0)}_2$, $\eta=k^{-1}\sup_z\norm{Dp(z)}_2$, and $D_L=L+L^{-1}$. Suppose
\begin{align}
 &D_L\eta+\eta^2<k^{-2}-1,\label{eq:detmargin}\\
 &(D_L+\Theta)\eta+2\eta^2<1-\Theta^2/4,\label{eq:ellmargin}\\
 &\eta<L^{-1},\qquad k(1+\eta)<1.\label{eq:othermargin}
\end{align}
Then $G$ is a global $C^1$ diffeomorphism, has nonreal eigenvalues with uniformly contracting modulus at every point, and obeys
\begin{align}
 0<\det DG&\le k^2(1+D_L\eta+\eta^2)<1,\label{eq:detrobust}\\
 \rho(DG)&\le k\sqrt{1+D_L\eta+\eta^2}<1.\label{eq:rhorobust}
\end{align}
Moreover, every disk centered at the origin with radius strictly greater than
\begin{equation}
 R_G=\frac{A+d_0}{1-k(1+\eta)}\label{eq:RG}
\end{equation}
is forward invariant and absorbing, and $G$ has a unique, locally attracting fixed point.

Suppose, in addition, that $F$ has a finite strict covering certificate for a two-shift for $F^n$, or for the two loops of \cref{cor:renewal}, satisfying the conditions~\eqref{eq:cover} of \cref{app:cv}. For each relation $N\overset{F^m}{\Longrightarrow}M$ in the certificate, let $\delta_u,\delta_s$ be its positive dimensionless margins in the two coordinates of the target chart $B_M^{-1}$ (\cref{app:cv}), and let $r_{M,u},r_{M,s}$ be the Euclidean norms of the two rows of $B_M^{-1}$, computed in the coordinates of \cref{eq:basebounds} in which $p$ is measured. Define $R_*$ as a bound for $\norm{F^j(z)}_2$ valid for every relation $N\overset{F^m}{\Longrightarrow}M$ of the certificate, every $z\in N$ and every $0\le j<m$, and set $S_m(\omega)=\sum_{j=0}^{m-1}\omega^j$. Assume that each relation satisfies
\begin{equation}
 (d_0+k\eta R_*)S_m\big(k(L+\eta)\big)
 <\min\left(\frac{\delta_u}{r_{M,u}},\frac{\delta_s}{r_{M,s}}\right).
 \label{eq:covermargin}
\end{equation}
Then $G$ satisfies the same covering relations, with positive, possibly smaller, margins, and has the same entropy lower bound. In particular, the generalized Markus--Yamabe conditions and positive entropy coexist on an open neighborhood of $F$ in the topology of the anchored norm. The global conclusions hold without any covering certificate, which is needed only for the entropy statement.
\end{theorem}

The global part is proved in \cref{proof:robust}, and the covering part and the growth bound \eqref{eq:robustgamma} in \cref{proof:coverrobust}.

The bound $R_*$ may be obtained from the radial inequality in \cref{eq:basebounds}, or from rigorous enclosures of the unperturbed edges. If instead $\norm{p}_\infty\le d$ is known, the left-hand side can be replaced by $dS_m(kL)$, which we call the bounded-displacement form of \cref{eq:covermargin}, and the last condition in \cref{eq:othermargin} is not needed, because $\norm{G(z)}_2\le k\norm{z}_2+A+d$. In that case the absorbing radius threshold is $(A+d)/(1-k)$.

Apart from the constants $k$ and $L$ of the base map and the sizes $d_0$ and $\eta$ of the perturbation, the quantities in \cref{eq:covermargin} are the margins $\delta_u$ and $\delta_s$, the row norms $r_{M,u}$ and $r_{M,s}$ and the bound $R_*$, which all come from the stored chart data. For our examples \cref{eq:covermargin} is much more restrictive than \crefrange{eq:detmargin}{eq:othermargin}, so the perturbations that preserve positive entropy form a much smaller neighborhood of $F$ than those that preserve the generalized conditions. The perturbation does not change the h-sets, so $N$ and the first h-set of the excursion, which must be disjoint for the two-shift, remain disjoint. Finally, the left-hand side of \cref{eq:covermargin} tends to zero with $d_0$ and $\eta$, while the right-hand side is positive because the margins of the certificate are strict, so \cref{eq:covermargin} holds for all sufficiently small perturbations.

\subsection{Application to the two explicit maps}\label{sec:robustapp}
We first evaluate the global bounds, which do not involve the covering chains. For the kicked twist, the normalized derivative is a product of a rotation and two shears, whose shear amplitudes are at most $0.1$ and $2.6$. The norm of a unit-determinant shear of amplitude $s$ is
\begin{equation}
 q(s)=\sqrt{1+s^2/4}+|s|/2,
 \qquad \norm{Df_0}_2\le q(0.1)q(2.6)<3.1.
 \label{eq:shearnorm}
\end{equation}
Thus \cref{eq:basebounds} holds with $k=(1+\tau)^{-1}$, $L=3.1$, $\Theta=1.96$, and $A=3.33k$. For the Gaussian map use the fixed rescaling $\Sigma=\operatorname{diag}(k,1)$, $k=\sqrt b$, so that, in the rescaled coordinates $z=(\hat u,\hat v)$,
\begin{equation}
 (\Sigma F_G\Sigma^{-1})(\hat u,\hat v)=(k\hat v,-k\hat u+a\e^{-\hat v^2}),\qquad
 k^{-1}D(\Sigma F_G\Sigma^{-1})=\begin{pmatrix}0&1\\-1&t/k\end{pmatrix}.
 \label{eq:gaussbalanced}
\end{equation}
With $a=2$ and $b=0.994009$, this gives $L=2.18$, $\Theta=1.721$, and $A=2$. \Cref{tab:tolerance} gives derivative tolerances calculated from \crefrange{eq:detmargin}{eq:rhorobust}. They guarantee the generalized conditions only, and the horseshoe needs the much smaller tolerances below.

\begin{table}[htbp]
 \centering\footnotesize
 \caption{Sufficient global perturbation tolerances, for $G=F+p$. The normalized tolerance is $\eta$, and the physical derivative tolerance is $k\eta$, in the coordinates of \cref{eq:basebounds}. The spectral-radius bounds are rounded upward. Persistence of a horseshoe additionally requires the covering tolerance~\eqref{eq:covermargin}, evaluated below from the chart data. The values of $\eta$ are the largest admissible values, rounded down.}\label{tab:tolerance}
 \begin{tabular}{lrrrrr}
 \toprule
 Map & $k$ & $L$ & $\Theta$ & $\eta$ & bound on $\rho(DG)$\\
 \midrule
 Kicked twist, $\tau=0.01$ & $1/1.01$ & $3.1$ & $1.96$ & $0.0058$ & $0.999895$\\
 Gaussian, rescaled & $0.997$ & $2.18$ & $1.721$ & $0.0022$ & $0.999893$\\
 \bottomrule
 \end{tabular}
\end{table}

Evaluating \cref{eq:covermargin} with the exact chart data gives an explicit open neighborhood of each map. For bounded perturbations, it suffices to impose the derivative tolerance in \cref{tab:tolerance} and $\norm{p}_\infty<d_*$, where
\begin{equation}
 d_*^{\rm twist}=2.0\times10^{-7}\ \ (\tau=0.01),\qquad d_*^{\rm Gauss}=9.3\times10^{-10}.
 \label{eq:displacetol}
\end{equation}
For the Gaussian map, $\norm{p}_\infty$ is measured in the rescaled coordinates of \cref{eq:gaussbalanced}. In the anchored norm, allowing unbounded displacements with small derivative, a sufficient condition is
\begin{equation}
 \norm{p(0)}_2+\sup_z\norm{Dp(z)}_2<
 \begin{cases}
  1.0\times10^{-8},&\text{kicked twist, }\tau=0.01,\\
  3.5\times10^{-11},&\text{Gaussian, rescaled}.
 \end{cases}\label{eq:anchoredtol}
\end{equation}
These bounds use $R_*=19$ and $26$, respectively, with row norms enclosed above by their absolute row sums. All tolerances are rounded down from the rigorous estimates. The tolerances are small because the h-sets are thin, which makes the right-hand side of \cref{eq:covermargin} small, and because the factor $S_m$ in \cref{eq:covermargin} grows geometrically with the number $m$ of iterates in a covering step. Since \cref{eq:covermargin} is only a sufficient condition, larger perturbations may still preserve the horseshoe.

\Cref{thm:robust} also gives new counterexamples with variable determinant. In the original twist coordinates consider the real-analytic perturbation
\begin{equation}
 G_\epsilon(x,y)=f_\tau(x,y)+\epsilon(\sin x,0).
 \label{eq:examplepert}
\end{equation}
It fixes the origin, has $\norm{p}_\infty\le|\epsilon|$ and $\norm{Dp}_\infty\le|\epsilon|$, and its determinant is generally variable:
\begin{equation}
 \det DG_\epsilon=k^2+\epsilon\cos x\,\partial_y(f_\tau)_2(x,y).
 \label{eq:vardet}
\end{equation}
Indeed, the added term at the origin is $\epsilon k\cos1$, while it vanishes at $x=\pi/2$. In particular, at $\tau=0.01$, the explicit choice $\epsilon=10^{-7}$ satisfies \crefrange{eq:detmargin}{eq:othermargin} and the bounded-displacement form of \cref{eq:covermargin}, that is, $\norm{p}_\infty\le10^{-7}<d_*^{\rm twist}$ in \cref{eq:displacetol}. It does not satisfy the anchored bound~\eqref{eq:anchoredtol}, which is not needed here. The resulting real-analytic map has variable determinant, a unique attracting fixed point, globally contracting nonreal Jacobian eigenvalues, bounded forward orbits, and $h_{\rm top}(G_\epsilon)\ge h_{5,40}>0.04173$.

\subsection{Quantitative composition-induced growth}
The robustness result also gives a lower bound on the growth produced by composing locally contracting steps. To make contact with \cite{CPSprx}, for an ergodic invariant measure $\nu$ define the mean damping and the excess growth by
\begin{equation}
 d_\nu=-\tfrac12\int\ln\det DG\,d\nu,\qquad
 \chi_{\rm geom}=\lambda_1-\int\ln\rho(DG)\,d\nu.
 \label{eq:excess}
\end{equation}
Under \cref{thm:robust}, the eigenvalues are nonreal, so $\ln\rho(DG)=\tfrac12\ln\det DG$. Thus, $\chi_{\rm geom}$ equals the maximal exponent $\gamma$ of the determinant-normalized cocycle, and
\begin{equation}
 \lambda_1=\gamma-d_\nu,\qquad
 \gamma\ge h_\nu(G)-\ln\!\left(k\sqrt{1+D_L\eta+\eta^2}\right)
 \label{eq:robustgamma}
\end{equation}
for the ergodic measures supplied by \cref{lem:entropy} and \cref{cor:renewal}. For the unperturbed examples, $\eta=0$, and \cref{tab:entropy} evaluates the lower bounds. At $\tau=0$ the damping $d_\nu$ vanishes, while the entropy bound $h_{5,40}$ still holds.

\begin{table}[htbp]
 \centering\footnotesize
 \caption{Lower bounds on entropy and on the growth rate $\gamma$ from the covering certificates and \cref{cor:renewal}. All rates are per original iteration, and the bounds refer to some ergodic invariant measure, not to the natural measure of an attractor. The lower bounds are rounded downward.}\label{tab:entropy}
 \begin{tabular}{lrrr}
 \toprule
 Map & $-\ln k$ & $h_{\rm top},\ \lambda_1$ (lower bound) & $\gamma$ (lower bound)\\
 \midrule
 Kicked twist, $\tau=0.01$ & $0.009950$ & $0.04173$ & $0.05168$\\
 Gaussian & $0.003005$ & $0.03911$ & $0.04211$\\
 \bottomrule
 \end{tabular}
\end{table}

\section{Computer-assisted evidence and reproducibility}\label{sec:verification}
The analytical results use no computed orbits. Each topological result reduces to a finite list of inequalities, and the archive contains the chart data and code that checks these inequalities from the stored charts, without repeating the numerical search that produced them.

\subsection{Chart design and interval verification}
The charts were designed numerically from approximate orbit locations, using multiple shooting, numerical eigendirections, and optimization of the widths. The same exploratory computations give the excursion lengths, angles and kick comparisons marked \lab{N} in \cref{sec:twist,sec:gauss}, and none of these numbers is used in the proofs. The final centers and chart matrices are interpreted as exact binary64 numbers, and all covering tests use the outward-rounded interval methods of \cref{app:cv}, with exact rational map parameters. The affine center continuations are likewise given by stored coefficients. The proofs use the stored charts and continuations as given, so the accuracy of the numerical search plays no role in them.

All $33$ relations for the kicked twist at each endpoint, all $22$ Gaussian relations, and the branching disjointness tests pass. For the parameter-uniform kicked-twist certificate, all $33$ relations on each of the $200$ parameter intervals pass, giving $6\,600$ verified relations in total. The interval endpoints are exact rationals, so the $200$ intervals cover $[0,0.01]$ exactly. \Cref{tab:certificates} gives the minimum margins over these charts.

\begin{table}[htbp]
 \centering\footnotesize
 \caption{Interval certificates. The unstable and stable margins are lower bounds in the dimensionless target charts. The branching bound is a lower bound on the unstable coordinate $\xi$, in the chart of $N$, of all vertices of $H_0$ for the kicked twist or $H_{24}$ for the Gaussian map, and a value larger than one proves that $N$ and this set are disjoint. All displayed margins are rounded down.}\label{tab:certificates}
 \begin{tabular}{lrrrr}
 \toprule
 Map or parameter interval & Relations & Unstable & Stable & Branching\\
 \midrule
 Kicked twist, $\tau=0$ & $33$ & $0.385$ & $0.228$ & $2.810$\\
 Kicked twist, $\tau=0.01$ & $33$ & $0.381$ & $0.198$ & $3.278$\\
 Kicked twist, $[0,0.01]$ & $6\,600$ & 0.377 & 0.115 & 2.810\\
 Gaussian & $22$ & $0.268$ & $0.147$ & $6.323$\\
 \bottomrule
 \end{tabular}
\end{table}

The periodic-orbit checks are separate from the covering tests. For each orbit they verify that the Krawczyk image of the box lies inside it, that a contraction test passes, and that no point of the box has a period that properly divides $P$. All six checks pass, including the kicked-twist period-five saddles at both endpoints, and the Gaussian fixed point, period-three sink, period-three saddle, and period-seven saddle. The ratio of the radius of the Krawczyk image to that of the box is below $4\times10^{-4}$ for all six orbits, and below $1.36\times10^{-4}$ for the four Gaussian ones. The certified stability classifications use interval trace and determinant bounds, whereas the multipliers quoted in \cref{sec:twist,sec:gauss} are numerical approximations.

\subsection{Reproducibility of the certificate and perturbation radii}
The archive contains the h-set charts and the exact parameter intervals, the periodic-orbit inputs, the interval verification drivers, and the verification logs. Its fixed-parameter verifier also encloses the row norms of the target charts and evaluates the bounded-displacement threshold. A separate script evaluates the anchored-norm bounds~\eqref{eq:anchoredtol} and the global spectral inequalities. A further script verifies in interval arithmetic the numerical constants used in the analytical proofs of \cref{app:proofs}. \Cref{fig:tangle} is generated from the stored charts.

\section{Discussion and conclusion}\label{sec:discussion}

We have given two explicit real-analytic diffeomorphisms of the plane that satisfy the generalized Markus--Yamabe conditions and have positive topological entropy: the kicked twist $f_\tau$ for every $\tau\in(0,0.01]$ (\cref{thm:twist}) and the Gaussian map of Addas-Zanata and Gomes (\cref{thm:gauss}). In both maps the Jacobian determinant is a constant $k^2$, with $k=(1+\tau)^{-1}$ for the kicked twist and $k=\sqrt b=0.997$ for the Gaussian map, so that $k<1$ except at the area-preserving endpoint $\tau=0$ of the kicked twist. Since the eigenvalues are nonreal, the Jacobian at every point is $k$ times a matrix of determinant one whose eigenvalues lie on the unit circle, and its spectral radius equals $k$. Every Jacobian thus has spectral radius less than one, and yet, along $\nu$-almost every orbit of the ergodic measures $\nu_\tau$ and $\nu_G$ of \cref{thm:twist,thm:gauss}, the products of Jacobians grow at the exponential rates $\lambda_1(\nu_\tau)\ge0.04173$ and $\lambda_1(\nu_G)\ge0.03911$. 
{\color{black} These examples establish a fundamental distinction between
the spectral stability of individual Jacobians and the
dynamical stability of their ordered products. Global
pointwise spectral contraction is compatible with robust
symbolic dynamics and positive Lyapunov exponents.
The instability thus emerges as a collective property
of successive tangent maps, generated by their geometric
composition along dynamically admissible trajectories.
The generalized Markus--Yamabe problem provides a
particularly stringent mathematical setting in which
this mechanism can be established rigorously. The
geometric origin and quantitative characterization of
this mechanism, which we call the non-normal dynamical
ratchet, are developed in our companion work~\cite{CPSprx}.}

By \cref{thm:robust},  the generalized Markus--Yamabe conditions and the certified horseshoe, with its entropy bound, survive small perturbations of either map.
The generalized conditions survive whenever the derivative of the perturbation satisfies \crefrange{eq:detmargin}{eq:othermargin}, and the horseshoe survives when, in addition, \cref{eq:covermargin} holds for every covering relation. The second requirement is much more restrictive, as \cref{tab:tolerance} and \cref{eq:displacetol} show. The perturbations may change the determinant and may grow linearly at infinity. \Cref{sec:robustapp} gives explicit radii for these neighborhoods around the kicked twist at $\tau=0.01$ and around the Gaussian map. The radii are small, and for the kicked twist the global tolerance shrinks to zero as the damping tends to zero, but the counterexamples are not isolated. By \cref{eq:robustgamma}, the determinant-normalized Jacobian products grow exponentially along $\nu$-almost every orbit, for the measures $\nu$ of \cref{cor:renewal}, at a rate at least the certified entropy bound minus the logarithm of the bound \cref{eq:rhorobust} on the spectral radius.

Our certificates give a compact invariant set with positive entropy. They do not show that this set attracts an open set, that it is uniformly hyperbolic, or that the stable and unstable manifolds of the saddle orbits intersect, transversally or not, and they give no information on the size of basins. Cone conditions verified in interval arithmetic could prove uniform hyperbolicity of the coded set and the existence of transverse homoclinic points. The perturbation radii of \cref{sec:robustapp} are only sufficient and probably far from sharp, and the basins of the sinks and of the horseshoe remain to be described. Typical orbits need not stay near the horseshoe, so the growth rate of tangent vectors along them can differ from the bound \cref{eq:robustgamma}, and the statistics of typical orbits are left to the physical theory of our related work \cite{CitroPetrilloSornette2026,CPSprx}.

\paragraph{Data and code availability} All data and code needed to reproduce the results are publicly available on \href{https://github.com/Vcitrounisa/Planar_Markus-Yamabe_counterexamples/tree/1193c32590d80a158b9acbbe50ca1aedaa57efe2}{GitHub (commit \texttt{1193c32})}. The archive contains the h-set charts and parameter intervals, the periodic-orbit inputs, the Python interval-arithmetic verification code with its logs, the scripts that evaluate the perturbation bounds and check the numerical constants of \cref{app:proofs}, and the script that generates \cref{fig:tangle}.

\appendix
\section{Analytical proofs}\label{app:proofs}
In these proofs the computer-assisted results enter only as hypotheses.

\subsection{Proof of the global properties of the kicked twist}\label{proof:twist}
The two factors in \cref{eq:kicked} are real-analytic area-preserving diffeomorphisms, with inverses obtained by reversing the rotation at the same radius and subtracting $g(x)$, respectively. Scaling by $k>0$ gives a real-analytic diffeomorphism with determinant $k^2$. Writing $R(\Phi)$ for a rotation and $J=R(\pi/2)$, for $w=S_g(z)\ne0$ the derivative is
\begin{equation}
 DT_*(w)=R(\Phi)(I+\kappa J\hat w\hat w^{\T}),\qquad
 Df_0=DT_*(w)(I+g'(x)\mathbf e_2\mathbf e_1^{\T}),\label{eq:twistderiv}
\end{equation}
with $\hat w=w/|w|$. At $w=0$, where $\kappa=0$, the formula holds with $DT_*(0)=R(1)$. This yields \cref{eq:tracekick,eq:alphabeta}.

To bound $\alpha$, put $\varsigma=r^2/(1+r^2)$, so $\Phi=1+0.2\varsigma$ and $\kappa=0.4\varsigma(1-\varsigma)$. Concavity of cosine gives
\begin{align}
 \alpha&\ge 2\cos1.2+(1-\varsigma)\big[2(\cos1-\cos1.2)-0.4\varsigma\sin1.2\big]\nonumber\\
 &\ge2\cos1.2-\frac{\big[0.4\sin1.2-2(\cos1-\cos1.2)\big]_+^2}{1.6\sin1.2}>0.7245,
 \label{eq:alphabound}
\end{align}
where $[x]_+=\max(x,0)$. Also $\alpha\le2\cos1<1.0807$, and the identity $\sin(\Phi+\psi)\sin\psi=(\cos\Phi-\cos(\Phi+2\psi))/2$ gives
\begin{equation}
 0<\sin1-0.1\le\beta\le\sin1.2+0.05(1+\cos1)<1.0091.
 \label{eq:betabound}
\end{equation}
These numerical inequalities, together with the numerical constants in \cref{eq:fixineq,eq:twistabsorb,eq:shearnorm} and the Gaussian constants of \cref{sec:robustapp}, are verified with the outward-rounded interval arithmetic of \cref{app:cv}, by the script \texttt{analytic\_bounds.py} in the accompanying archive. Since $0\le u^2(1-u)\le2$ for $u\in[-1,1]$, \cref{eq:gprime} follows. Combining the bounds gives $-1.90<\tr Df_0<1.96$, and \cref{eq:twistspectrum} follows from the characteristic polynomial and determinant one of the normalized derivative. \Cref{eq:shearnorm} follows from the singular values of the two shears in \cref{eq:twistderiv}.

For the fixed-point condition, $g(0)=0$. In complex notation a fixed point satisfies $ig(x)=\Delta z$, with $\Delta=(1+\tau)\e^{-i\Phi}-1\ne0$. If $x=0$, it follows that $z=0$. Otherwise, taking the real part of $z=ig(x)/\Delta$ gives
\begin{equation}
 \frac{g(x)}{x}=-\frac{(1+\tau)+(1+\tau)^{-1}-2\cos\Phi}{\sin\Phi}
 \le-2\tan(\Phi/2)\le-2\tan(1/2)<-1.09.
 \label{eq:fixineq}
\end{equation}
This contradicts the lower bound $-13/15$ for $g(x)/x$ from \cref{eq:gprime} and the mean value theorem. Finally,
\begin{equation}
 |g(x)|\le1.3(2+1/3+2/9)<3.33,\qquad
 \norm{f_\tau(z)}_2\le k(\norm{z}_2+3.33).
 \label{eq:twistabsorb}
\end{equation}
For $\tau>0$, the scalar recursion bounds $\limsup_n\norm{f_\tau^n(z)}_2\le3.33/\tau$, and every disk centered at the origin with a strictly larger radius is forward invariant and eventually entered. The spectral bound at the fixed point gives local attraction. This proves the analytical part of \cref{thm:twist}.

\subsection{Proof of the global properties of the Gaussian map}\label{proof:gauss}
The determinant in \cref{eq:gaussjac} is $b>0$, and the inverse of \cref{eq:gaussrec} is $(u',v')\mapsto((a\e^{-{u'}^2}-v')/b,u')$. The discriminant is $t^2-4b<0$ under the given inequality, and the rescaling of \cref{eq:gaussbalanced} gives $\norm{\Sigma F_G\Sigma^{-1}(z)}_2\le k\norm{z}_2+a$. In the rescaled coordinates, all sufficiently large disks centered at the origin are thus absorbing. The fixed point solves
\begin{equation}
 (1+b)x^*=a\e^{-{x^*}^2}.\label{eq:gaussfixed}
\end{equation}
For $a>0$ the solution is positive, and the left-hand side increases while the right-hand side decreases on the positive half-line. This proves uniqueness, and the local spectral condition proves attraction. The normalized derivative in \cref{eq:gaussbalanced} has largest singular value $q(t/k)$, giving the constants of \cref{sec:robustapp}.

\subsection[Proof of the entropy lemma]{Proof of \cref{lem:entropy}}\label{proof:entropy}
A lift of the uniform Bernoulli measure of entropy $\ln|\mathcal A|$ through the continuous surjection $\pi$ exists on $\mathcal K$, and averaging its iterates under $F^n$ gives an invariant lift by compactness. The ergodic decomposition contains an ergodic component $\tilde\nu$ projecting onto the same Bernoulli measure, since that measure is ergodic. Metric entropy cannot increase under a factor, and hence $h_{\tilde\nu}(F^n)\ge\ln|\mathcal A|$. The measure
\begin{equation}
 \nu=\frac1n\sum_{j=0}^{n-1}(F^j)_*\tilde\nu\label{eq:liftmeasure}
\end{equation}
is invariant and ergodic for $F$: an $F$-invariant measurable set is $F^n$-invariant, and has the same measure in every summand, equal to zero or one. By affinity and the iterate formula for metric entropy, $h_\nu(F)=h_{\tilde\nu}(F^n)/n\ge\ln|\mathcal A|/n$. Applying Ruelle's inequality \cite{Ruelle1978} to $F^{-1}$, which has the same metric entropy, gives at least one negative exponent for $F$. In dimension two there can therefore be only one positive exponent, and Ruelle's inequality for $F$ yields $\lambda_1\ge h_\nu(F)$. The variational principle gives the topological bound. On the compact support all required derivative and inverse-derivative integrability conditions hold. Ruelle's inequality is stated for compact manifolds, but by isotopy extension $F$ can be replaced by a diffeomorphism that agrees with $F$ on a neighborhood of $\mathcal K_F$ and with a linear isometry outside a large disk, which extends to the sphere and leaves $\nu$ and its exponents unchanged. Finally,
\begin{equation}
 \lambda_1+\lambda_2=\int\ln|\det DF|\,d\nu\le\ln b_+\label{eq:sumexp}
\end{equation}
under the determinant hypothesis, proving \cref{eq:entropy2}.

\subsection[Proof of the renewal bound]{Proof of \cref{cor:renewal}}\label{proof:renewal}
Call $\mathsf a$ the loop $N\Rightarrow N$ and $\mathsf b$ the loop through $H$. For $m\ge1$, let $W_m$ be the set of finite words in $\mathsf a$ and $\mathsf b$ of total iterate length $m$, and $C_m=|W_m|$. Thus $C_m=C_{m-\ell_1}+C_{m-\ell_2}$ for $m\ge1$, with $C_0=1$ and $C_m=0$ for $m<0$. Every bi-infinite sequence in $W_m^{\mathbb Z}$ is a bi-infinite chain of covering relations. Let $\mathcal K_m\subset N$ be the set of points that follow such a chain with returns to $N$ at all multiples of $m$. It is invariant under $F^m$, and it is compact: the pairs $(z,s)$ such that $z$ follows $s$ form a closed subset of $N\times W_m^{\mathbb Z}$, and $\mathcal K_m$ is its projection. For $z\in\mathcal K_m$ the word followed between consecutive multiples of $m$ is unique. Indeed, at each time $j$ at which a loop of the chain starts, beginning with the multiples of $m$, the point $F^{j+\ell_1}(z)$ lies in $N$ if the next loop is $\mathsf a$ and in $H$ if it is $\mathsf b$, and these sets are disjoint, so the loops are determined one after another. Only this disjointness is used, and the other h-sets of the second loop need not be disjoint from $N$. By the existence theorem for chains of covering relations \cite[Theorem~9 and Corollary~12]{ZgliczynskiGidea2004}, every sequence in $W_m^{\mathbb Z}$ is followed by at least one point of $N$, so the resulting itinerary map $\pi:\mathcal K_m\to W_m^{\mathbb Z}$ is onto and satisfies $\pi\circ F^m=\sigma\circ\pi$. It is continuous, since each coordinate is determined by finitely many memberships in the disjoint compact sets $N$ and $H$. For each $m$ with $C_m\ge2$, \cref{lem:entropy} with $\mathcal A=W_m$ and $n=m$ gives an ergodic measure with $\lambda_1(\nu)\ge h_\nu(F)\ge\ln C_m/m$ and $\lambda_2(\nu)\le\ln b_+-\ln C_m/m$.

The concatenation map from $W_m\times W_{m'}$ to $W_{m+m'}$ is injective, because a word has at most one prefix of iterate length $m$, so $C_{m+m'}\ge C_mC_{m'}$. Since $C_m>0$ for all sufficiently large multiples of $\gcd(\ell_1,\ell_2)$, Fekete's lemma gives convergence of $\ln C_m/m$ along these multiples to its supremum over $m\ge1$ with $C_m>0$. The generating function $\sum_mC_mz^m=(1-z^{\ell_1}-z^{\ell_2})^{-1}$ has nonnegative coefficients, so by Pringsheim's theorem its radius of convergence is its smallest positive pole, $\e^{-h_{\ell_1,\ell_2}}$, so that $h_{\ell_1,\ell_2}$ is the standard entropy of the renewal system generated by the two loops \cite{LindMarcus1995}. Therefore $\sup_{m\ge1,\,C_m>0}\ln C_m/m=h_{\ell_1,\ell_2}$, and every $h<h_{\ell_1,\ell_2}$ is exceeded by $\ln C_m/m$ for some $m$ with $C_m\ge2$. 
{\color{black} All sets $\bigcup_{j=0}^{m-1} F^j(\mathcal K_m)$ lie in the invariant
set $K_\infty$ of points whose orbits follow some bi-infinite
concatenation of $\mathsf a$ and $\mathsf b$, including all intermediate
iterate phases. Compactness of $K_\infty$ follows by
representing the two loops as a finite directed graph with
unit-time transitions and projecting the closed set of
admissible bi-infinite trajectories onto the phase space.
Consequently, $h_{\rm top}(F|_{K_\infty})\geq h_{\ell_1,\ell_2}$.}
The interval enclosures $h_{5,40}>0.04173$ and $h_{6,40}>0.03911$ are checked in \texttt{analytic\_bounds.py}, by verifying $\e^{-\ell_1h}+\e^{-\ell_2h}>1$ at these values.

\subsection[Proof of the robustness theorem: global margins and invertibility]{Proof of \cref{thm:robust}: global margins and invertibility}\label{proof:robust}
At any point, write $k^{-1}DG=A_0+E$, with $A_0=k^{-1}DF$, $\det A_0=1$, and $\norm{E}_2\le\eta$. For a $2\times2$ matrix the determinant expansion is exact:
\begin{equation}
 \det(A_0+E)=1+\tr(\operatorname{adj}A_0\,E)+\det E.\label{eq:detexpand}
\end{equation}
The singular values of $A_0$ are $s$ and $s^{-1}$, $1\le s\le L$, so the nuclear norm of its adjugate is $s+s^{-1}\le D_L$. The trace duality inequality and $|\det E|\le\eta^2$ imply
\begin{equation}
 1-D_L\eta-\eta^2\le\det(A_0+E)\le1+D_L\eta+\eta^2,
 \qquad |\tr(A_0+E)|\le \Theta+2\eta.\label{eq:dettracebounds}
\end{equation}
\Cref{eq:ellmargin} is precisely the sufficient inequality $(\Theta+2\eta)^2<4(1-D_L\eta-\eta^2)$. In particular the determinant is positive, and the eigenvalues are nonreal. \Cref{eq:detmargin,eq:dettracebounds} prove \cref{eq:detrobust,eq:rhorobust}.

Nonsingularity of $DG$ gives only local invertibility, so we prove global invertibility directly. The map $F^{-1}$ is globally Lipschitz with constant $L/k$, because $\norm{(DF)^{-1}}_2\le L/k$. Consequently $p\circ F^{-1}$ has Lipschitz constant at most $L\eta<1$. For every target $y$, the equation $u=y-p(F^{-1}(u))$ has a unique solution by the contraction mapping theorem. Hence $G=(\operatorname{Id}+p\circ F^{-1})\circ F$ is bijective, and its nonsingular derivative gives the global $C^1$ inverse.

The displacement bound $\norm{p(z)}_2\le d_0+k\eta\norm{z}_2$ yields
\begin{equation}
 \norm{G(z)}_2\le k(1+\eta)\norm{z}_2+A+d_0.\label{eq:radialG}
\end{equation}
The last inequality of \cref{eq:othermargin} now proves the absorbing-disk bound. To prove uniqueness as well as existence of the fixed point, apply the proper local-diffeomorphism criterion to $\Psi=\operatorname{Id}-G$. Its derivative is nonsingular by \cref{eq:rhorobust}, and \cref{eq:radialG} gives
\begin{equation}
 \norm{\Psi(z)}_2\ge[1-k(1+\eta)]\norm{z}_2-A-d_0\ \longrightarrow\ \infty
 \quad\text{as }\norm{z}_2\to\infty.\label{eq:proper}
\end{equation}
By \cref{eq:proper}, $\Psi$ is proper. Its image is therefore closed, and it is also open because $\Psi$ is a local diffeomorphism, so $\Psi$ maps $\RR^2$ onto itself. A proper surjective local diffeomorphism is a covering map, and since $\RR^2$ is simply connected the covering has a single sheet, so $\Psi$ is a global diffeomorphism. Thus $\Psi(z)=0$ has a unique solution, which is a locally attracting fixed point by \cref{eq:rhorobust}. The same proof applies with the alternative bounded-displacement estimate after \cref{eq:covermargin}.

\subsection{Proof of the covering tolerance and the growth bound}\label{proof:coverrobust}
The finite-orbit estimate uses the global Lipschitz constant $\omega=k(L+\eta)$ of $G$. For $z\in N$, put $e_j=\norm{G^j(z)-F^j(z)}_2$. Then
\begin{equation}
 e_{j+1}\le\omega e_j+d_0+k\eta\norm{F^j(z)}_2,
 \qquad e_m\le(d_0+k\eta R_*)S_m(\omega).\label{eq:erroriter}
\end{equation}
The covering inequalities are written in the chart of the target set $M$, with unstable coordinate $X$ and stable coordinate $Y$ as in \cref{eq:charts}, and for $F$ they hold with margins $\delta_u$ in $X$ and $\delta_s$ in $Y$. Replacing $F^m(z)$ by $G^m(z)$ moves the point by at most $e_m$, so by the Cauchy--Schwarz inequality $X$ changes by at most $r_{M,u}e_m$ and $Y$ by at most $r_{M,s}e_m$. Condition \cref{eq:covermargin} makes both changes smaller than the corresponding margins, so every strict inequality of the certificate still holds for $G$. The perturbation does not change the h-sets, so the sets that must be disjoint remain disjoint. For bounded displacement, the same estimate using $F$ rather than $G$ as the Lipschitz map gives $e_m\le dS_m(kL)$. In both cases the loops of the certificate persist, and \cref{lem:entropy}, for a two-shift, or \cref{cor:renewal}, for two loops of different lengths, gives the entropy and exponent bounds, with $b_+=k^2(1+D_L\eta+\eta^2)$. Since there are only finitely many strict covers, all conditions hold for sufficiently small $d_0$ and $\eta$, which proves openness. The determinant-normalized cocycle subtracts $\frac12\int\ln\det DG\,d\nu$ from each exponent, and combining this identity with \cref{eq:entropy,eq:rhorobust} gives \cref{eq:robustgamma}.

\section{Computer-assisted certification methods}\label{app:cv}
This appendix states the sufficient conditions for covering relations that we verify and describes the interval arithmetic used to verify them.

\subsection{Covering relations and the two-shift}
A planar h-set is a parallelogram $N=\{c_N+B_N(\xi,\zeta)^\T: |\xi|,|\zeta|\le1\}$ with invertible frame matrix $B_N$. For $N\overset{F^m}{\Longrightarrow}M$, write the image in target coordinates as
\begin{equation}
 (X,Y)^\T=B_M^{-1}(F^m(z)-c_M).\label{eq:charts}
\end{equation}
Sufficient conditions for a strict covering relation \cite{ZgliczynskiGidea2004} are, possibly after exchanging the exit edges $\xi=-1$ and $\xi=1$,
\begin{align}
 X|_{\xi=-1}&\le-1-\delta_u,\qquad X|_{\xi=1}\ge1+\delta_u,\nonumber\\
 |Y|&\le1-\delta_s\quad\text{on }N,
 \qquad \delta_u,\delta_s>0.\label{eq:cover}
\end{align}
For $t\in[0,1]$, the homotopy $(1-t)(X,Y)+t(\pm2\xi,0)$ keeps the images of the exit edges $\xi=\pm1$ outside the band $|X|\le1$ and keeps $|Y|<1$, which is the homotopy condition of \cite{ZgliczynskiGidea2004}. Since $F^m$ is a homeomorphism, the image of the boundary of $N$ bounds its image, and the extrema of the linear coordinate $Y$ occur on that boundary. Thus all tests can be performed on the four edges. A covering graph gives an orbit for every bi-infinite itinerary, by the theorem of \cite{ZgliczynskiGidea2004} for finite chains and compactness. Two loops of equal iterate length whose paths reach disjoint h-sets at a common intermediate time give a continuous onto itinerary map on the compact set of points following the loops, and hence a semiconjugacy to the full two-shift. Loops of different lengths are treated in the proof of \cref{cor:renewal}.

\subsection{\texorpdfstring{Interval enclosures, periodic orbits, and margins}{Interval enclosures, periodic orbits, and margins}}
In the supplied interval modules, basic arithmetic uses outward rounding of the IEEE binary64 operations. Exact decimal and rational constants are enclosed using rational comparisons. The constant $\pi$ is enclosed by Machin's identity and the alternating arctangent series with rational remainder bounds, and $\e$ by its factorial series with a geometric tail bound. For the sine and cosine, argument reduction uses that enclosure of $2\pi$, and the Taylor polynomials of degrees $31$ and $30$ are evaluated with interval operations. At the reduced argument $y$ their remainder bounds are
\begin{equation}
 |R_{\sin}|\le\frac{|y|^{33}}{33!},\qquad |R_{\cos}|\le\frac{|y|^{32}}{32!}.\label{eq:trigremainder}
\end{equation}
The endpoint exponential uses $x=n+r$ with integer $n$, $|r|\le1$, and degree $21$, with the safe remainder bound $3|r|^{22}/22!$. All powers and coefficients in these bounds are themselves enclosed by interval operations. Midpoint extensions use the elementary second-order remainder bound, and the computed covering margins are rounded downward. These methods are used in all the certificates in \cref{tab:certificates}.

For an edge piece $Q$ with center $\hat z$, the interval mean-value enclosure is
\begin{equation}
 F^m(Q)\subset F^m(\hat z)+[D(F^m)](Q-\hat z).\label{eq:MV}
\end{equation}
The derivative is enclosed by a product of interval Jacobians along successive interval hulls. Edges start with $32$ subintervals, and subdivisions are bisected until the strict inequalities are established or a depth limit is reached. For a parameter-uniform relation, the centers are affine functions $c(\tau)=c(\tau_j)+(\tau-\tau_j)c'(\tau_j)$, and the mean-value enclosure includes the parameter direction, with $\partial_\tau f_\tau=-f_\tau/(1+\tau)$. The factor $k=(1+\tau)^{-1}$ is enclosed as an interval over the whole parameter interval in every map and Jacobian evaluation. A strict Krawczyk inclusion in a small box for $F^{P}(z)-z=0$, accompanied by a contraction test and exclusion of proper divisor periods, verifies the periodic orbits \cite{Krawczyk1969,Moore1977,Tucker2011}.

The interval arithmetic, the maps and the covering tests are implemented in the modules \texttt{ia.py}, \texttt{maps.py} and \texttt{cover.py}, which come with the verification drivers and charts described in \cref{sec:verification}. The row norms and edge margins used in \cref{eq:covermargin} are enclosed from the same data, so the robustness theorem is applied to exactly the charts that certify the horseshoes.

\bibliographystyle{siamplain}
\bibliography{Markus-Yamabe_SIADS}

\end{document}